\documentclass[11pt]{article}
\usepackage[T1]{fontenc}
\usepackage{lmodern}
\usepackage[english]{babel}
\usepackage{amsmath,amsthm,amssymb,mathtools,booktabs}
\usepackage{microtype,xcolor}
\usepackage[tmargin=2.1cm,bmargin=2.1cm,lmargin=2.3cm,rmargin=2.3cm]{geometry}
\usepackage{cite}
\usepackage[hidelinks]{hyperref}
\hypersetup{pdftitle={Extremal Mostar Indices of Graphs of Given Order},
  pdfauthor={Nannan Chen, Miao Liu, Zijian Ren, Guangfu Wang}}
\newtheorem{theorem}{Theorem}[section]
\newtheorem{proposition}[theorem]{Proposition}
\newtheorem{conj}[theorem]{Conjecture}
\newtheorem{lemma}[theorem]{Lemma}
\DeclareMathOperator{\Mo}{Mo}
\DeclareMathOperator{\irr}{irr}
\DeclareMathOperator{\dist}{dist}
\DeclareMathOperator{\diam}{diam}
\title{Extremal Mostar Indices of Graphs of Given Order}
\author{Nannan Chen\thanks{School of Mathematics, Shandong University, Jinan, China. Email: \texttt{chennannan@mail.sdu.edu.cn}.}
\quad Miao Liu\thanks{Research Center for Mathematics and Interdisciplinary Sciences, Shandong University, Qingdao, China. Email: \texttt{liumiao10300403@163.com}.}
\quad Zijian Ren\thanks{School of Mathematical Sciences and LPMC, Nankai University. Email: \texttt{2120250113@mail.nankai.edu.cn}.}
\quad Guangfu Wang\thanks{School of Mathematics and Information Sciences, Yantai University, Yantai, Shandong, 264005, China.
Email: \texttt{gfwang@ytu.edu.cn}.}}
\date{}

\begin{document}
\maketitle\vspace{-1em}

\begin{abstract}
We determine that among connected graphs of order $n\ge 3$, the maximum values of the Mostar index and its additively weighted variant are
  $$\max_{1\le q<n} q(n-q)(n-q-1)
  \quad\text{and}\quad
  \max_{1\le q<n} q(n-q)(n-q-1)(n+q-1),$$
respectively.
In each case, the extremal graphs are precisely the complete split graphs $K_q\vee\overline{K_{n-q}}$ for which $q$ attains the corresponding maximum. 

\end{abstract}

\section{Introduction}
For an edge $uv$ of a graph $G$, the quantity $\lvert d_G(u)-d_G(v)\rvert$ measures the local degree imbalance across that edge. Albertson~\cite{Albertson1997} introduced the {\it irregularity} 
$$\irr(G)=\sum_{uv\in E(G)}\lvert d_G(u)-d_G(v)\rvert$$
and proved the asymptotically sharp upper bound $\irr(G)<4n^3/27$ for graphs of order $n$. For positive integers $a$ and $b$, let $S_{a,b}=K_a\vee\overline{K_{b}}$ denote the \emph{complete split graph} obtained by joining every vertex of a clique of order $a$ to every vertex of an independent set of size $b$. Abdo, Cohen, and Dimitrov~\cite[Theorem~2.2]{AbdoCohenDimitrov2014} showed that, among all graphs of order $n\ge 3$, the irregularity is maximized by $S_{\lfloor n/3 \rfloor, \lceil 2n/3 \rceil}$. Only when $n\equiv2\pmod3$ is there a second maximizer, namely $S_{\lceil n/3 \rceil, \lfloor 2n/3 \rfloor}$. 

The Mostar index is a distance-based analogue of Albertson's irregularity.  For an edge $uv$ of a connected graph $G$, let $n_G(u,v)$ denote the number of vertices closer to $u$ than to $v$. We call $|n_G(u,v)-n_G(v,u)|$ the {\it distance imbalance} of $uv$. In 2018, Do\v{s}li\'c et al.~\cite{DoslicEtAl2018} defined the \emph{Mostar index} of $G$ as the sum of these imbalances,
\[
  \Mo(G)=\sum_{uv\in E(G)}|n_G(u,v)-n_G(v,u)|.
\]
They determined its extremal values for trees and unicyclic graphs. Subsequent work treated chemical trees and trees with prescribed parameters~\cite{DengLi2021}, bicyclic graphs~\cite{Tepeh2019}, and cacti~\cite{HayatZhouCacti2019}. Related questions for graphs of prescribed girth or with a given number of cut edges are discussed in~\cite{Asmat2027} and in the corrections of Liu, Chen, and Jahanbani~\cite[Sections~3.3--3.5]{LiuChenJahanbani2027}. For a survey, see Ali and Do\v{s}li\'c~\cite{AliDoslic2021}.

If $G$ has diameter at most two, then for every edge $uv$, it holds that 
$$n_G(u,v)-n_G(v,u)=d_G(u)-d_G(v),$$ 
as shown in Lemma~\ref{lem:local}. Consequently, $\Mo(G)=\irr(G)$~\cite[Theorem~5]{DehgardiAzari2020}. For larger diameters the two indices can differ. For instance, $\Mo(P_4)=4$ whereas $\irr(P_4)=2$. The difference $\Mo(G)-\irr(G)$ has been studied in~\cite{GaoXuDoslic2021}.

For the complete split graph $S_{q,n-q}$, the $q(n-q)$ edges between the two parts each contribute $n-q-1$, and the edges inside the clique contribute zero. Thus
\begin{equation}\label{eq:split-value}
 \Mo(S_{q,n-q})=\irr(S_{q,n-q})=q(n-q)(n-q-1).
\end{equation}
By the result of Abdo, Cohen, and Dimitrov, $S_{\lfloor n/3 \rfloor, \lceil 2n/3 \rceil}$ maximizes $\Mo$ among graphs of order $n\ge 3$ and diameter at most two. When $3$ divides $n$, Do\v{s}li\'c et al.~\cite{DoslicEtAl2018} conjectured that the diameter restriction can be dropped. 
\begin{conj}[{\cite[Conjecture~20]{DoslicEtAl2018}}]\label{conj:mostar}
If $n$ is a positive integer divisible by $3$, then $S_{n/3,\,2n/3}$ maximizes the Mostar index among all connected graphs of order $n$.
\end{conj}

For arbitrary $n\ge 3$, the conjectured clique size is $\lfloor n/3 \rfloor$~\cite[Conjecture~4.3]{DamnjanovicEtAl2026}. The values in~\cite[Table~1]{AlizadehInverse2024} confirm the conjecture for $3\le n\le 11$. For general connected graphs, Geneson and Tsai~\cite{GenesonTsai2022} proved the upper bound $(5/24+o(1))n^3$. Miklavi\v{c} et al. proved the bound $4n^3/27$ for split graphs~\cite{MiklavicEtAl2023} and $\sqrt{3}n^3/18$ for bipartite graphs. They subsequently improved the general upper bound to $(2/\sqrt{3}-1)n^3$~\cite{MiklavicEtAl2024}. The latter bound is asymptotically sharp for the larger quantity 
$$\sum_{uv\in E(G)}\left(n-\min\{d_{G}(u),d_{G}(v)\}\right).$$
Since $2/\sqrt{3}-1>4/27$, bounding this sum alone cannot yield the conjectured leading constant. Henning et al.~\cite{HenningEtAl2024} obtained bounds in terms of maximum degree. 

The following theorem settles Conjecture~\ref{conj:mostar} and characterizes all extremal graphs for every $n\ge 3$. Li~\cite{LiMostar2026} proves the same result by induction, deleting a vertex of minimum degree bound an auxiliary for graphs of given order and size. We give a different proof that also applies to the additively weighted index. 

\begin{theorem}\label{thm:main}
Let $G$ be a connected graph of order $n\geq3$. Then
\begin{equation*}
\begin{aligned}
  \Mo(G)
  \leq\max_{1\leq q\leq n-1}q(n-q)(n-q-1)
  =\left\lfloor\frac n3\right\rfloor
    \left\lceil\frac{2n}{3}\right\rceil
    \left(\left\lceil\frac{2n}{3}\right\rceil-1\right).
\end{aligned}
\end{equation*}
Equality holds if and only if  $G\cong S_{\lfloor n/3\rfloor,\lceil2n/3\rceil}$ or, when $n\equiv2\pmod3$, $G\cong S_{\lceil n/3\rceil,\lfloor2n/3\rfloor}$. 
\end{theorem}

One can also weight the distance imbalance of each edge by the sum of its endpoint degrees. Arockiaraj et al.~\cite{Arockiaraj2020} introduced the \emph{additively weighted Mostar index}
\[
  \Mo^+(G)=\sum_{uv\in E(G)}(d_G(u)+d_G(v))|n_G(u,v)-n_G(v,u)|.
\]
Extremal problems for $\Mo^+$ have been studied for trees and unicyclic graphs~\cite{Zhen2023}, bicyclic graphs~\cite{HeLiu2024}, and cacti~\cite{LiuZhen2024}.

For a graph $G$ of diameter at most two, the distance imbalance of each edge $uv$ is $|d_{G}(u)-d_G(v)|$. Hence
\[
  \Mo^+(G)=\sum_{uv\in E(G)}|d_G(u)^2-d_G(v)^2|=:cM_2(G).
\]
The sum on the right is the \emph{complementary second Zagreb index}, also known as the \emph{modified Albertson index}~\cite{YousafBhattiAli2020}. Furtula and Oz~\cite[Conjecture~1]{FurtulaOz2025} conjectured that every connected graph maximizing $cM_2$ at a given order is a complete split graph. For a generalization to a family of degree-based indices, see Majstorovi\'c Ergoti\'c and Do\v{s}li\'c~\cite{Majstorovic2026}. Gao~\cite{Gao2025} proved the following result without assuming connectedness. 

\begin{theorem}[{\cite[Theorem~1]{Gao2025}}]\label{thm:Gao}
Let $G$ be a graph of order $n\ge3$ maximizing $cM_2(G)$ among all graphs of order $n$. Then $G\cong S_{q,n-q}$ for some $1\le q<n$.
\end{theorem}

In $S_{q,n-q}$, the edges within the clique have zero distance imbalance. Each of only the $q(n-q)$ edges between the two parts has degree sum $n+q-1$ and distance imbalance $n-q-1$. Thus
\begin{equation}\label{eq:split-weighted}
  cM_2(S_{q,n-q})=\Mo^+(S_{q,n-q})=q(n-q)(n-q-1)(n+q-1).
\end{equation}
Since every complete split graph has diameter at most two, Theorem~\ref{thm:Gao} and~\eqref{eq:split-weighted} give the maximum of $\Mo^+$ among graphs of diameter at most two. Our second theorem shows that the same bound holds for all connected graphs of order $n$ and that every graph attaining it is a complete split graph. 

\begin{theorem}\label{w:thm:main}
Every connected graph $G$ of order $n\ge3$ satisfies
\[
 \Mo^+(G)\le \max_{1\le q<n}q(n-q)(n-q-1)(n+q-1).
\]
Equality holds if and only if $G\cong S_{q,n-q}$ for some integer $q$ attaining the displayed maximum.
\end{theorem}

Both proofs start with the same estimate. We order the vertices by degree and count triangles to bound the total distance imbalance in terms of the numbers of later neighbors.
For $\Mo$, we can optimize these numbers separately. For $\Mo^+$, the degrees of the later neighbors also enter the bound. We use discrete concavity to compare all the terms with those of a single complete split graph.

\section{Preliminaries}\label{sec:preliminaries}

All graphs are finite and simple. For a vertex $u$ of a graph $G$, let $N_G(u)$ be its neighborhood and $d_G(u)=|N_G(u)|$ its degree.
Write $N_G[u]=N_G(u)\cup\{u\}$ for its closed neighborhood.
For distinct vertices $u,v$, write $c_G(u,v)=|N_G(u)\cap N_G(v)|$.
Let $\overline G$ denote the complement of $G$.
If $G$ is connected, write $\dist_G(u,v)$ for the distance between $u$ and $v$ and $\diam(G)$ for the diameter of $G$.
Recall that for each edge $uv$,
\[
  n_G(u,v)=\bigl|\{w\in V(G):\dist_G(w,u)<\dist_G(w,v)\}\bigr|.
\]

\begin{lemma}\label{lem:local}
For every edge $uv$ of a connected graph $G$,
\[
  |n_G(u,v)-n_G(v,u)|\le |d_G(u)-d_G(v)|+c_{\overline G}(u,v).
\]
If $\diam(G)\le2$, then $n_G(u,v)-n_G(v,u)=d_G(u)-d_G(v)$.
\end{lemma}

\begin{proof}
Among the vertices in $N_G(u)\cup N_G(v)$, those closer to $u$ than to $v$ are precisely $u$ and the $d_G(u)-1-c_G(u,v)$ neighbors of $u$ at distance two from $v$. Thus, by symmetry, the contribution of these vertices to
$n_G(u,v)-n_G(v,u)$ is
\[
  (d_G(u)-c_G(u,v))-(d_G(v)-c_G(u,v))
  =d_G(u)-d_G(v).
\]

The remaining $c_{\overline G}(u,v)$ vertices are adjacent to neither $u$ nor $v$, and each contributes $1$, $-1$, or $0$.
Hence
\[
  |n_G(u,v)-n_G(v,u)|
  \le |d_G(u)-d_G(v)|+c_{\overline G}(u,v).
\]
If $\diam(G)\le 2$, all these remaining vertices are at distance two from both $u$ and $v$, so their contributions vanish. 
\end{proof}

Let $G$ be a connected graph of order $n$ and set $H=\overline G$. The error term in Lemma~\ref{lem:local} counts common neighbors in $H$.
Since $d_H(u)=n-1-d_G(u)$, the degree difference also has the same absolute value in $G$ and $H$.
Thus, for every nonedge $uv$ of $H$,
\[
  |n_G(u,v)-n_G(v,u)|\le |d_H(u)-d_H(v)|+c_H(u,v).
\]
This suggests the following sum for an arbitrary graph $H$. Assign a nonnegative weight $w_u$ to each vertex and define 
\begin{equation}\label{eq:complement}
 F_w(H)=\sum_{uv\notin E(H)}(w_u+w_v)
 \bigl(|d_H(u)-d_H(v)|+c_H(u,v)\bigr),
\end{equation}
where the sum is over unordered pairs of distinct nonadjacent vertices.
For connected $G$ we have
\begin{equation}\label{eq:both}
 \sum_{uv\in E(G)}(w_u+w_v)|n_G(u,v)-n_G(v,u)|\le F_w(\overline G).
\end{equation}
Taking $w_u=1/2$ for every $u$ gives $\Mo(G)$ on the left, while taking $w_u=d_G(u)$ gives $\Mo^+(G)$.

We next bound $F_w(\overline G)$ for an arbitrary graph $G$ of order $n$.
Label its vertices so that $d_1\le\cdots\le d_n$, where $d_i=d_G(i)$.
Break ties arbitrarily and fix the resulting order. Orient each edge from its earlier endpoint to its later endpoint, and write
\[
 p_i=\bigl|N_G(i)\cap\{i+1,\ldots,n\}\bigr|
\]
for the outdegree of $i$. Equivalently, $p_i$ is the degree of $i$ after deleting vertices $1,\ldots,i-1$.
Thus $d_i-p_i$ counts its earlier neighbors, $p_i\le n-i$, and $\sum_i p_i=|E(G)|$.
Since $\min\{d_i,d_j\}=d_i$ on each edge $i\to j$, grouping edges by their earlier endpoint gives
\[
 \sum_{ij\in E(G)}\bigl(n-\min\{d_i,d_j\}\bigr)
 =\sum_{i=1}^n p_i(n-d_i),
\]
as observed by Miklavi\v{c} et al.~\cite{MiklavicEtAl2024}, who write $e_i$ for $p_i$.
To bound $F_w(\overline G)$ we also need to count triangles. Each triangle $i<j<k$ determines both a pair of later neighbors of $i$ and a directed path through $j$. Counting these two configurations will allow us to eliminate the common-neighbor term.
We keep this ordering and orientation in Sections~\ref{sec:main-proof} and~\ref{sec:weighted}.
The quantity $U_w(G)$ below may depend on the order chosen among vertices of equal degree. All bounds hold for every such choice.

\begin{lemma}\label{lem:ordered}
For any graph $G$ with the ordering above and any nonnegative vertex weights,
\begin{equation}\label{eq:ordered}
 F_w(\overline G)\le U_w(G)
 :=\sum_{i\to j}\bigl[(n-1-p_i)w_i+(n-2p_i)w_j\bigr].
\end{equation}
Suppose that $w_i>0$ whenever $d_i>0$. Then equality holds in~\eqref{eq:ordered} if and only if
\begin{equation}\label{eq:later}
 N_G[i]\subseteq N_G[j]\qquad\text{for every edge }i\to j.
\end{equation}
\end{lemma}

\begin{proof}
For an edge $i\to j$, we have $d_i\le d_j$, and the union $N_G(i)\cup N_G(j)$ contains both endpoints. Hence
\[
  d_j-d_i+c_{\overline G}(i,j)
  =d_j-d_i+n-|N_G(i)\cup N_G(j)|=n-2d_i+c_G(i,j).
\]
This improves on the bound $n-d_i$ used in~\cite{MiklavicEtAl2024} by $d_i-c_G(i,j)$, the number of neighbors of $i$ that are not neighbors of $j$. 

We now bound the contribution of $c_G(i,j)$ after summing over the edges. Each triangle $i<j<k$ contributes $2(w_i+w_j+w_k)$ to $\sum_{i\to j}c_G(i,j)(w_i+w_j)$.
Count $2w_i$ at its first vertex and $2(w_j+w_k)$ along the path $i\to j\to k$.
Dropping the requirement that the third edge be present in each count gives
\begin{equation}\label{eq:triple-count}
 \sum_{i\to j}c_G(i,j)(w_i+w_j)
 \le 2\sum_i\binom{p_i}{2}w_i
    +2\sum_{i\to j}(d_i-p_i)(w_i+w_j).
\end{equation}
Indeed, there are $\binom{p_i}{2}$ pairs of later neighbors of $i$, and each edge $i\to j$ ends a directed path of length two in $d_i-p_i$ ways.
Since $2\sum_i\binom{p_i}{2}w_i=\sum_{i\to j}(p_i-1)w_i$, we obtain
\begin{align*}
 F_w(\overline G)
 &\le\sum_{i\to j}\bigl[(n-2d_i)(w_i+w_j)+(p_i-1)w_i
                         +2(d_i-p_i)(w_i+w_j)\bigr]\\
 &=\sum_{i\to j}\bigl[(n-1-p_i)w_i+(n-2p_i)w_j\bigr]=U_w(G).
\end{align*}

The only extra terms in~\eqref{eq:triple-count} come from induced paths on three vertices.
For $i<j<k$, the extra weight is $2w_i$ if the center is $i$, $2(w_j+w_k)$ if the center is $j$, and zero if the center is $k$.
Equality holds precisely when all these extra weights vanish. If all nonisolated vertices have positive weight, this means that the center of every induced three-vertex path comes last.
This is equivalent to~\eqref{eq:later}. Indeed, a vertex in $N_G[i]\setminus N_G[j]$ for an edge $i\to j$ forms such a path with center $i$ preceding $j$, and every path whose center is not last gives such a vertex.
\end{proof}

As $d_i\le d_j$ for $i\to j$, condition~\eqref{eq:later} says that adjacent vertices have comparable closed neighborhoods. These are precisely the \emph{trivially perfect graphs}~\cite{Golumbic1978}.
Indeed, two adjacent vertices have incomparable closed neighborhoods exactly when they are the middle vertices of an induced $P_4$ or lie on an induced $C_4$.
To see this, choose one vertex in each neighborhood difference. They complete the edge to an induced $C_4$ if adjacent and to an induced $P_4$ otherwise. The converse follows by inspecting either graph.

In a complete split graph every edge has a universal endpoint. Thus $c_{\overline G}(i,j)=0$ and $N_G[i]\subseteq N_G[j]$ for each edge $i\to j$. Since the diameter is at most two, Lemma~\ref{lem:local} gives equality in~\eqref{eq:both} for either choice of weights. The neighborhood inclusion gives equality in~\eqref{eq:ordered} by Lemma~\ref{lem:ordered}.
For $1\le q<n$, order $S_{q,n-q}$ with its $n-q$ independent vertices first. Each has $q$ later neighbors, and each clique vertex is adjacent to all vertices after it. Hence
\begin{equation}\label{eq:split-sequence}
 p_i=\min\{q,n-i\},\qquad 1\le i\le n.
\end{equation}
It remains to show that for each of our two choices of weights, some graph with these outdegrees maximizes $U_w(G)$.

\section{The Mostar index}\label{sec:main-proof}

Take $w_i=1/2$ for every $i$. For connected $G$, inequality~\eqref{eq:both} and Lemma~\ref{lem:ordered} give
\[
 \Mo(G)\le F_w(\overline G)\le U_w(G)
 =\sum_{i=1}^n \frac{p_i(2n-1-3p_i)}2.
\]
Each summand depends only on $p_i$. We maximize it over $0\le p_i\le n-i$ and use~\eqref{eq:split-sequence} to see that a single complete split graph attains all these maxima simultaneously.

\begin{proposition}\label{prop:aux}
Let $G$ be a graph of order $n\ge3$ and set $w_i=\tfrac12$ for every vertex $i$. Then
\[
 U_w(G)\le\max_{1\le q<n}q(n-q)(n-q-1).
\]
The quantity $U_w(G)$ attains the maximum if and only if, for every $i$,
\begin{equation}\label{eq:increments}
 \min\!\left\{\left\lfloor\frac n3\right\rfloor,n-i\right\}
 \le p_i\le
 \min\!\left\{\left\lfloor\frac{n+1}{3}\right\rfloor,n-i\right\}.
\end{equation}
\end{proposition}

\begin{proof}
Write
\[
 U_w(G)=\sum_{i=1}^n\frac{p_i(2n-1-3p_i)}2
       =\sum_{i=1}^n\sum_{j=1}^{p_i}(n+1-3j).
\]
The terms $n+1-3j$ decrease with $j$. They are positive up to $j=\lfloor n/3\rfloor$, and the next term is zero if $n\equiv2\pmod3$ and negative otherwise.
Thus, subject to $p_i\le n-i$, the $i$th inner sum is maximal precisely when~\eqref{eq:increments} holds.

By~\eqref{eq:split-sequence}, $S_{q,n-q}$ with $q=\lfloor n/3\rfloor$ attains all these maxima simultaneously. Hence
\[
 U_w(G)\le\max_{1\le q<n}U_w(S_{q,n-q})
 =\max_{1\le q<n}q(n-q)(n-q-1),
\]
where the last equality follows from~\eqref{eq:split-value} and equality in~\eqref{eq:both} and~\eqref{eq:ordered} for complete split graphs.
\end{proof}

\begin{proof}[Proof of Theorem~\ref{thm:main}]
With $w_i=\tfrac12$, inequality~\eqref{eq:both} and Proposition~\ref{prop:aux} give
\[
 \Mo(G)\le F_w(\overline G)\le U_w(G)
 \le\max_{1\le q<n}q(n-q)(n-q-1).
\]
The proof of Proposition~\ref{prop:aux} shows that $q=\lfloor n/3\rfloor$ attains the maximum.
Substituting $n-q=\lceil2n/3\rceil$ gives the stated value.

Suppose now that $G$ attains this value. All three inequalities are then equalities.
Since every weight is positive, Lemma~\ref{lem:ordered} gives~\eqref{eq:later}, while Proposition~\ref{prop:aux} gives~\eqref{eq:increments}.
In particular, every neighbor $i$ of $n$ satisfies $N_G[i]\subseteq N_G[n]$.
Thus no edge joins $N_G[n]$ to its complement. As $G$ is connected, $N_G[n]=V(G)$, so $n$ is universal and $\diam(G)\le2$.

It follows from Lemma~\ref{lem:local} that $\Mo(G)=\irr(G)$. Using equality in the first bound and expanding~\eqref{eq:complement}, we obtain
\[
 0=F_w(\overline G)-\Mo(G)=\sum_{i\to j}c_{\overline G}(i,j).
\]
All summands are nonnegative, so $c_{\overline G}(i,j)=0$ for every edge $i\to j$. Thus every vertex is adjacent to at least one of $i$ and $j$.
Together with~\eqref{eq:later}, this gives
\[
 V(G)=N_G[i]\cup N_G[j]=N_G[j].
\]
Thus the later endpoint of every edge is universal, and the nonuniversal vertices form an independent set.
Since $\Mo(K_n)=0$ and the maximum is positive for $n\ge3$, we have $G\cong S_{q,n-q}$, where $q$ is the number of universal vertices and $1\le q<n$.

By~\eqref{eq:split-sequence}, $p_1=q$ in $S_{q,n-q}$. Thus~\eqref{eq:increments} at $i=1$ gives
$\lfloor n/3\rfloor\le q\le\lfloor(n+1)/3\rfloor$.
Conversely, for any $q$ in this range, the outdegrees in~\eqref{eq:split-sequence} satisfy~\eqref{eq:increments} for every $i$, and the complete split graph gives equality in~\eqref{eq:both} and~\eqref{eq:ordered}.
The only possibilities are $q=\lfloor n/3\rfloor$ and, when $n\equiv2\pmod3$, $q=\lceil n/3\rceil$.
\end{proof}

\section{The additively weighted Mostar index}\label{sec:weighted}

Take $w_i=d_i$ for every $i$. For connected $G$, inequality~\eqref{eq:both} and Lemma~\ref{lem:ordered} give
\[
 \Mo^+(G)\le F_w(\overline G)\le U_w(G)
 =\sum_{i\to j}\bigl[(n-1-p_i)d_i+(n-2p_i)d_j\bigr].
\]
The term associated with $i$ now involves the degrees of its outneighbors. We will still compare $G$ with a single complete split graph.
For a suitable $q$, we obtain a common bound for the first $n-q$ vertices. For the last $q$ vertices we use the sharper restriction $p_i\le n-i$. These two estimates correspond to the two parts of the outdegree sequence in~\eqref{eq:split-sequence}.

\begin{proposition}\label{prop:weighted-aux}
Let $G$ be a graph of order $n\ge3$ and set $w_i=d_G(i)$ for every vertex $i$. Then
\[
 U_w(G)\le\max_{1\le q<n}q(n-q)(n-q-1)(n+q-1).
\]
Each of $U_w(G)$ and $F_w(\overline G)$ attains the displayed maximum if and only if $G\cong S_{q,n-q}$ for some integer $q$ attaining that maximum.
\end{proposition}

\begin{proof}
Let $S_i=\sum_{i\to j}d_j$. Grouping the edges by their initial vertices gives
\[
 U_w(G)=\sum_{i=1}^n\bigl[p_i(n-1-p_i)d_i+(n-2p_i)S_i\bigr].
\]
We first rewrite the sum so that the coefficient of $d_i$ is nonpositive. This will allow us to use the lower bound $d_i\ge p_i$.
Set
\[
 h=\lfloor n/2\rfloor,\qquad A=h(n-1-h),\qquad
 B_t=A-t(n-1-t)\quad(0\le t<n).
\]
The maximum of $t(n-1-t)$ over integers $0\le t<n$ is $A$, so $B_t\ge0$.
Also, $B_{t-1}-B_t=n-2t$, and hence $B_0\ge\cdots\ge B_h=0$.

Each edge contributes one to $\sum_i p_i$ and two to $\sum_i d_i$.
Adding $A(2p_i-d_i)$ to the $i$th summand therefore leaves the total unchanged. We obtain $U_w(G)=\sum_i u_i$, where
\begin{equation}\label{eq:balance}
 \begin{aligned}
 u_i=2Ap_i+(n-2p_i)S_i-B_{p_i}d_i=nA+(n-2p_i)(S_i-A)-B_{p_i}d_i.
 \end{aligned}
\end{equation}

\medskip
\noindent\emph{Choosing the clique size.}
Let $\sigma_t=\sum_{j>n-t}d_j$ be the sum of the $t$ largest degrees, with $\sigma_0=0$.
For $0\le t\le h$ and $x\ge0$, write
\[
 f_t(x)=nA+(n-2t)(\sigma_t-A)-B_t x.
\]
If $p_i\le h$, then $n-2p_i\ge0$ and $S_i\le\sigma_{p_i}$. Since $B_{p_i}\ge0$ and $d_i\ge p_i$, we have
\[
 u_i\le f_{p_i}(d_i)\le f_{p_i}(p_i).
\]
Choose $q$ to be the largest integer maximizing $f_t(t)$ over $0\le t\le h$.
We have $q\ge1$ because $f_1(1)=A+(n-2)(1+d_n)>0=f_0(0)$.
Thus $u_i\le f_q(q)$ whenever $p_i\le h$, with strict inequality if $q<p_i\le h$.

If $p_i>h$, the coefficient of $S_i$ in~\eqref{eq:balance} is negative.
Every outneighbor of $i$ has degree at least $d_i\ge p_i$, so $S_i\ge p_i^2>h^2\ge A$.
Taking just $h$ of these outneighbors gives $\sigma_h\ge hp_i\ge A$. As $B_h=0$, it follows that
\[
 u_i<nA\le nA+(n-2h)(\sigma_h-A)=f_h(h)\le f_q(q).
\]
Therefore, in any case,
\begin{equation}\label{eq:common}
 u_i\le f_q(q)\quad\text{for every }i,\qquad
 u_i<f_q(q)\quad\text{if }p_i>q.
\end{equation}

\medskip
\noindent\emph{The last $q$ vertices.}
For $0\le r<q$, let $i=n-r$. Only $r$ vertices follow $i$, so $p_i\le r<q$.
We claim that $u_i\le f_r(d_i)$. To see this, first compare $f_{p_i}$ and $f_q$ at the same argument. We have
\begin{align*}
 f_q(d_i)-f_{p_i}(d_i)
 &=f_q(q)-f_{p_i}(p_i)+B_{p_i}(d_i-p_i)-B_q(d_i-q)\\
 &=f_q(q)-f_{p_i}(p_i)+(B_{p_i}-B_q)(d_i-p_i)+B_q(q-p_i)\ge0.
\end{align*}
The last line uses the choice of $q$, the inequalities $B_{p_i}\ge B_q\ge0$ and $d_i\ge p_i$.

For fixed $x\ge0$, the sequence $f_t(x)$ is concave in $t$. Indeed, since $\sigma_t-\sigma_{t-1}=d_{n-t+1}$ and $B_{t-1}-B_t=n-2t$, we have
\[
 f_t(x)-f_{t-1}(x)=2(A-\sigma_{t-1})+(n-2t)(x+d_{n-t+1}).
\]
The first term is nonincreasing in $t$. For $1\le t\le h$, both factors in the second term are nonnegative and nonincreasing, so the successive differences are nonincreasing.
Since $p_i\le r<q$, concavity now gives
\[
 f_r(d_i)\ge
 \frac{q-r}{q-p_i}f_{p_i}(d_i)+\frac{r-p_i}{q-p_i}f_q(d_i)
 \ge f_{p_i}(d_i)\ge u_i.
\]
Combining this estimate with~\eqref{eq:common} for the first $n-q$ vertices yields
\begin{equation}\label{eq:direct-comparison}
 U_w(G)\le (n-q)f_q(q)+\sum_{r=0}^{q-1}f_r(d_{n-r}).
\end{equation}

\medskip
\noindent\emph{Comparison with $S_{q,n-q}$.}
Only the last $q$ degrees occur on the right of~\eqref{eq:direct-comparison}.
For $0\le r<q$, the degree $d_{n-r}$ occurs in $\sigma_t$ exactly when $t>r$.
It also occurs in $-B_r d_{n-r}$. Its total coefficient is therefore
\begin{align*}
 (n-q)(n-2q)+\sum_{t=r+1}^{q-1}(n-2t)-B_r
 &=(n-q)(n-2q)-B_{q-1}\\
 &=(n-q)(n-q-1)-A.
\end{align*}
Here the sum telescopes to $B_r-B_{q-1}$. The coefficient is nonnegative because
\[
 (n-q)(n-q-1)\ge(n-h)(n-h-1)\ge h(n-h-1)=A.
\]
Keeping $q$ fixed, we may thus replace each of the last $q$ degrees by $n-1$ in~\eqref{eq:direct-comparison}.

After this substitution, $\sigma_t=t(n-1)$ for $t\le q$.
In $S_{q,n-q}$ the first $n-q$ vertices have degree and outdegree $q$, and vertex $n-r$ has degree $n-1$ and outdegree $r$ for $0\le r<q$. All outneighbors are universal, so $S_i=p_i(n-1)$ throughout.
By~\eqref{eq:balance}, the resulting right-hand side is exactly $U_w(S_{q,n-q})$. Consequently,
\begin{equation}\label{eq:degree-deficit}
 \begin{aligned}
 U_w(G)&\le U_w(S_{q,n-q})-\bigl((n-q)(n-q-1)-A\bigr)
              \sum_{j=n-q+1}^{n}(n-1-d_j).
 \end{aligned}
\end{equation}
For every $1\le q<n$, the complete split graph gives equality in~\eqref{eq:both} and~\eqref{eq:ordered}. By~\eqref{eq:split-weighted},
\[
 F_w(\overline{S_{q,n-q}})=U_w(S_{q,n-q})
 =q(n-q)(n-q-1)(n+q-1),
\]
where the vertex weights are the degrees in $S_{q,n-q}$. This proves the upper bounds and their attainment.

\medskip
\noindent\emph{Equality.}
Suppose $U_w(G)$ attains the maximum in the proposition.
Then our choice of $q$ must also maximize $q(n-q)(n-q-1)(n+q-1)$.
The coefficient in~\eqref{eq:degree-deficit} can vanish only when $n=2h$ and $q=h$. In this case $h\ge2$ and decreasing $q$ from $h$ to $h-1$ increases the value by
\[
 (h-1)(h+1)h(3h-2)-h^2(h-1)(3h-1)=2h(h-1)^2>0.
\]
Hence the coefficient is strictly positive, and~\eqref{eq:degree-deficit} forces the last $q$ vertices to be universal.

Equality in~\eqref{eq:direct-comparison} also requires $u_i=f_q(q)$ for every $i\le n-q$. By~\eqref{eq:common}, each such vertex has $p_i\le q$. Its $q$ universal neighbors already lie after it, so it has no other later neighbor. Thus the first $n-q$ vertices are independent and $G\cong S_{q,n-q}$.
Finally, if $F_w(\overline G)$ attains the same bound, then so does $U_w(G)$ by Lemma~\ref{lem:ordered}.
\end{proof}

\begin{proof}[Proof of Theorem~\ref{w:thm:main}]
With $w_i=d_G(i)$, Lemma~\ref{lem:local} and Proposition~\ref{prop:weighted-aux} give
\[
 \Mo^+(G)\le F_w(\overline G)\le U_w(G)
 \le\max_{1\le q<n}q(n-q)(n-q-1)(n+q-1).
\]
If $\Mo^+(G)$ attains this maximum, then so does $U_w(G)$. Proposition~\ref{prop:weighted-aux} forces $G\cong S_{q,n-q}$ for a maximizing $q$.
Conversely, every such graph attains the maximum by~\eqref{eq:split-weighted}.
\end{proof} 

\section*{Acknowledgements}
Miao Liu is supported by the Youth Student Fundamental Research Funds of Shandong University and by the National Natural Science Foundation of China under Grant Nos.~12571352 and 12231014.

This project originated during the fourth ECOPRO Student Research Program, held at the Institute for Basic Science (IBS) in South Korea in the summer of 2026. The authors developed the proof strategy for the Mostar index and established the initial part of the proof independently. 
The authors then observed that the method could extend to the weighted setting and used ChatGPT to work out parts of that argument.
The authors reviewed, verified, and reorganized the resulting arguments.
During revision, ChatGPT also assisted with the common counting argument, the analysis of equality, the simplification of the weighted proof, and the editing of the manuscript.
The authors take full responsibility for the mathematical content of the paper.

\begingroup
\small
\sloppy
\interlinepenalty=10000
\bibliographystyle{abbrv}
\bibliography{Mostar_refs}
\endgroup
\end{document}